\documentclass[11pt,a4paper]{article}
\usepackage[textwidth=143mm,textheight=218mm,centering,a4paper]{geometry}
\usepackage{amsmath,amssymb,amsthm}
\ifdefined\XeTeXversion
  \DeclareFontShape{TU}{lmr}{m}{n}{<->"[lmroman10-regular]:mapping=tex-text;"}{}
  \DeclareFontShape{TU}{lmr}{b}{n}{<->"[lmroman10-bold]:mapping=tex-text;"}{}
  \DeclareFontShape{TU}{lmss}{m}{n}{<->"[lmsans10-regular]:mapping=tex-text;"}{}
  \DeclareFontShape{TU}{lmr}{m}{it}{<->"[lmroman10-italic]:mapping=tex-text;"}{}
\fi
\DeclareFontShape{OMX}{cmex}{m}{n}{<->cmex10}{}
\DeclareFontShape{OMS}{cmsy}{m}{n}{<-7.5>cmsy7<7.5-9>cmsy8<9->cmsy10}{}
\usepackage[hidelinks]{hyperref}
\newtheorem{theorem}{Theorem}
\newtheorem{lemma}[theorem]{Lemma}
\newtheorem{proposition}[theorem]{Proposition}
\newtheorem{corollary}[theorem]{Corollary}
\theoremstyle{remark}
\newtheorem{remark}[theorem]{Remark}

\newcommand{\ind}{\mathbf{1}}
\newcommand{\G}{\mathcal G}
\hypersetup{pdftitle={Mean-Field Error Bounds for Random Batch Particle Systems with Mollified Coulomb-Type Forces},pdfauthor={AAA and BBB}}
\newcommand{\R}{\mathbb R}
\newcommand{\E}{\mathbb E}
\newcommand{\Prb}{\mathbb P}
\newcommand{\dd}{\mathrm d}

\newcommand{\ee}{\widetilde e}
\newcommand{\code}[1]{\textnormal{\small\sffamily\let\oldus\_\def\_{\oldus\allowbreak}#1}}
\title{Mean-Field Error Bounds for Random Batch Particle Systems with Mollified Coulomb-Type Forces}
\author{Jingyuan Hu, Yueying Yang, Li Chen and Zhiwen Zhang}
\date{}
\begin{document}
\maketitle

\begin{abstract}
We consider a system of Brownian particles in which the drift of each particle is obtained by sampling a Coulomb-type force over a random batch. The force is mollified at length \(N^{-\beta}\), where \(N\) denotes the total number of particles. We compare this system with independent particles following the mean field at the same length. Suppose that the batch size is of order \(N^\rho\), the time between partitions is of order \(N^{-\nu}\), and the reference densities have a common bound on a finite time interval. Set \(\omega=\min\{1,\rho+\nu\}\). For \(0<\beta<\omega/d\), the maximum trajectory error stays below \(N^{-\alpha}\) with arbitrarily high algebraic probability for every \(0<\alpha<(\omega-(d-2)\beta)/2\). The statement includes the Newtonian and screened Newtonian forces in any dimension \(d\ge2\). The proof estimates the integrated sampling error by the time spent with each partner. At the critical singularity, diffusion of an earlier displacement over a short interval reduces its subsequent contribution to the near force.
\end{abstract}

\tableofcontents
\clearpage

\section{Introduction}

\subsection{The setting}
Let \(u(t,x)\) describe the spatial probability density of particles diffusing in \(\R^d\), where \(d\ge2\). An individual at \(x\) feels the vector \(K(x-y)\) from an individual at \(y\). With diffusion coefficient \(\sigma>0\), the density equation and its force field are
\begin{equation}\label{pde0}
 \partial_t u=\sigma\Delta u-\nabla\cdot(u b),\qquad
 b(t,x)=\int_{\R^d}K(x-y)u(t,y)\dd y,\qquad u(0)=u_0.
\end{equation}
The integral uses the density at the current time. For the gradient of the Newtonian potential this is the drift induced by an instantaneous elliptic field. Multiplying the force by a positive or negative constant permits either sign of the interaction. The probability estimate below uses the magnitude and spatial increments of the force. Its assumptions on the continuum solution are stated separately.

To approximate the force with a finite population one can average over all the other particles. In this procedure one evaluation of all drifts uses \(N(N-1)\) directed pair contributions. Another possibility is to divide the population into random batches and to compute the average only inside the batch of the tagged particle. The work per evaluation becomes \(N(p-1)\), where \(p\) is the common batch size. A single uniform partition gives each other label the same chance of interacting with the tagged particle. Successive partitions allow that particle to sample more of the population. We ask how the number of partners and the time between partitions enter an estimate for individual trajectories when \(K\) has a critical singularity.

Let \(\varphi\in C_c^\infty(\R^d)\) be nonnegative, supported in the unit ball, and normalized to have integral one. For a length \(\eta>0\) put
\begin{equation}\label{moll}
 \varphi_\eta(z)=\eta^{-d}\varphi(z/\eta),\qquad
 K^\eta(x)=(\varphi_\eta*K)(x)=\int_{\R^d}\varphi(z)K(x-\eta z)\dd z .
\end{equation}
We will use \(\eta=N^{-\beta}\). The estimates use the mass, regularity, positivity and support of the mollifier and allow arbitrary angular dependence. For each label \(i\) let \(\xi_i\) be its initial position and \(W_i\) a standard \(d\)-dimensional Brownian motion. The \(\xi_i\) have common law \(u_0(x)\dd x\) and are independent. The Brownian motions are independent across labels and independent of the initial configuration.

For orientation, the fully connected mollified system is
\begin{equation}\label{full}
 \dd X_i^\eta(t)=\frac{1}{N-1}\sum_{j\ne i}K^\eta(X_i^\eta(t)-X_j^\eta(t))\dd t
                 +\sqrt{2\sigma}\dd W_i(t).
\end{equation}
The random batch system has \(2\le p\le N\) with \(p\mid N\). At each time \(n\tau\), \(n=0,1,\ldots\), sample an independent uniform partition into sets of size \(p\), independently of the positions at time zero and of all Brownian paths. One construction permutes the labels uniformly and then groups consecutive labels in groups of \(p\). Denote by \(B_t(i)\) the batch of \(i\) during the half-open interval containing \(t\), and write
\begin{equation}\label{Q}
 Q_i^tG(x)=\sum_{j\ne i}w_{ij}(t)G(x_i-x_j),\qquad
 w_{ij}(t)=\frac{\ind_{\{j\in B_t(i)\}}}{p-1}\quad(j\ne i),\quad w_{ii}=0 .
\end{equation}
Here \(G\) may be a scalar function or a vector field. At each time the weights in a row sum to one. The random batch paths solve
\begin{equation}\label{rbm}
 \dd\widetilde X_i^\eta(t)=Q_i^t K^\eta(\widetilde X^\eta(t))\dd t+
               \sqrt{2\sigma}\dd W_i(t),\qquad \widetilde X_i^\eta(0)=\xi_i .
\end{equation}
The drift may change on a refresh. The paths in \eqref{rbm} are continuous through that time. A refresh introduces a new partition and continues the Brownian motion already assigned to each label.

To perform a trajectory comparison, use the same mollification in the continuum equation. Denote the reference density by \(u_t^\eta\) and write
\begin{align}
 b_t^\eta &= K^\eta*u_t^\eta,&
 \partial_t u^\eta &= \sigma\Delta u^\eta-\nabla\cdot(u^\eta b^\eta),&
 u^\eta_{t=0}&=u_0. \label{pde}\\
 \dd\overline X_i^\eta(t)&=b_t^\eta(\overline X_i^\eta(t))\dd t+
                                  \sqrt{2\sigma}\dd W_i(t),&
 \overline X_i^\eta(0)&=\xi_i. \label{mf}
\end{align}
In \eqref{mf} the continuum drift is deterministic. At a fixed smoothing length the reference paths are measurable functions of their respective initial positions and Brownian paths. They are therefore independent copies and independent of the partition sequence. Within the pair \((\widetilde X_i^\eta,\overline X_i^\eta)\) the initial position and the entire noise path agree. In particular the error
\[
 \ee_i(t)=\widetilde X_i^\eta(t)-\overline X_i^\eta(t)
\]
is an integral in time of a drift difference. This identity allows us to estimate its maximum over a continuum of times. No time-integration scheme is part of the model.

\subsection{Related results}

\paragraph{The form of the comparison.}
The nonlinear diffusion in \eqref{mf} belongs to the class of processes introduced by McKean \cite{McK}. A classical coupling for propagation of chaos pairs each particle with a nonlinear process driven by the same Brownian motion, using independent reference processes across labels \cite{Szn,CD}. For regular interactions, the stability estimate of Dobrushin \cite{Dob} illustrates how a Lipschitz bound for the force enters a comparison of measures. In the present problem even the Lipschitz constant of the mollified force may grow like \(\eta^{-d}\). There is a second issue. An estimate for the law of a fixed number of particles, even a sharp one as in the entropy hierarchy of Lacker \cite{Lacker}, concerns fewer labels than the maximum in \eqref{goal}. Here the two members of each pair of trajectories must remain close under the prescribed coupling.

\paragraph{Random batches.}
In the random batch method of Jin, Li and Liu \cite{JLL}, conditioning on a fixed configuration makes a single batch average an unbiased estimator of the full empirical force. During the ensuing interval the particles evolve under that very partition. The distinction between strong and weak errors for this evolution is quantified in \cite{JLLweights} for particles with disparate species and weights. Daus, Fellner and J\"ungel \cite{DFJ} treat a multi-species system with species-dependent batching. Ye and Zhou \cite{YZ} also account for the error of time discretization. In \eqref{rbm} the refresh interval specifies the duration of an interaction and all positions evolve continuously.

The order in which the limits are taken matters. For fixed batch size and refresh interval, Jin and Li \cite{JL} identify a discrete evolution of the one-particle law at the refresh times. They then recover the nonlinear Fokker--Planck equation as the interval tends to zero. Huang, Jin and Li \cite{HJL} compare the joint law directly with the tensorized mean-field law by scaled relative entropy. Li, Wang and Jin \cite{LWJ} estimate the entropy of the marginal of \(k\) particles by coupling random partitions in a hierarchy. In our scaling \(p\) grows with \(N\), so that even a fixed refresh interval is admissible. To see how much a shorter interval can improve the trajectory estimate, we keep track of the total time for which each pair of labels interacts.

There are several ways of sampling a Coulomb interaction. Jin, Li and Sun \cite{JLS} discuss a splitting of the singular kernel for second-order particle dynamics. The random batch Ewald method of Jin, Li, Xu and Zhao \cite{JLXZ} samples Fourier modes in the long-range part of the interaction. In \eqref{rbm} the sample consists of particle labels and each sampled pair contributes the entire mollified force. The spatial splitting in Section~\ref{ideas} is introduced only in the estimates.

\paragraph{Singular forces and microscopic trajectories.}
For Vlasov equations, Hauray and Jabin \cite{HJ} relate the admissible cutoff to the singularity of the force. Boers and Pickl \cite{BP} estimate the largest deviation of microscopic trajectories by excluding atypical initial configurations. Lazarovici and Pickl \cite{LP} treat the three-dimensional Vlasov--Poisson force with a cutoff approaching the interparticle scale. In the presence of noise in velocity, Carrillo, Choi and Salem \cite{CCS} obtain a quantitative empirical-measure estimate for a polynomial cutoff, while Huang, Liu and Pickl \cite{HLP} exploit the Brownian increments to control the maximal trajectory error. In \eqref{rbm} diffusion acts directly on the positions. We use the resulting spatial smoothing to estimate the effect of an earlier displacement on a later encounter.

\paragraph{Attraction, repulsion and circulation.}
For the attractive Newtonian drift in the plane, \eqref{pde0} is the parabolic--elliptic version of the chemotaxis model of Keller and Segel \cite{KS}. The critical mass in this problem separates different regimes of evolution of the continuum density \cite{DP,BDP}. This distinction motivates the time interval in the density hypothesis below. Our use of the word \emph{critical} for the force refers to the logarithmic divergence of its mean absolute slope, which occurs for either sign.

Godinho and Qui\~ninao \cite{GQ} prove propagation of chaos for a milder singularity in a planar Keller--Segel model. For the Coulomb singularity itself, Fournier and Jourdain \cite{FJ} analyze the relative positions of Brownian particles and Cattiaux and P\'ed\`eches \cite{CP} study existence and uniqueness for the particle dynamics. Tardy \cite{Tardy} proves subsequential weak convergence of the empirical measure in the subcritical and critical regimes. Fournier and Tardy \cite{FT} describe the collisions preceding explosion in the supercritical case. Fetecau, Huang and Sun \cite{FHS} establish propagation of chaos with no-flux boundary conditions on bounded convex domains.

Changing the direction of the force can change the collision mechanism without changing its order of singularity. For repulsive Coulomb particles, Liu and Yang \cite{LY} prove noncollision and obtain a global mean-field limit without a cutoff in two dimensions. A rotation of the planar Newtonian force through a right angle gives the Biot--Savart kernel up to normalization. Fournier, Hauray and Mischler \cite{FHM} study the associated viscous vortex system. Both vector fields satisfy the same size and increment bounds used below.

\paragraph{Energy estimates and moderate interactions.}
The relative entropy estimates of Jabin and Wang \cite{JW} cover rough kernels including the two-dimensional Biot--Savart kernel. For singular attraction, Bresch, Jabin and Wang \cite{BJW} use modulated free energy to account for the competition between interaction and diffusion. Modulated energy also yields mean-field convergence for Coulomb and Riesz flows \cite{Ser,NRS}. Rosenzweig and Serfaty \cite{RS} study the effect of additive noise on singular Riesz flows in the whole space, and Chodron de Courcel, Rosenzweig and Serfaty \cite{CRS} obtain sharp uniform-in-time estimates in the periodic setting. These methods exploit the structure of the interaction energy or the law of the particle system. Our assumptions are formulated directly in terms of increments of a vector field.

A shrinking smoothing length also arises in the moderate interaction regime studied by Oelschl\"ager \cite{Oel}. Olivera, Richard and Toma\v{s}evi\'c \cite{ORT} use semigroup estimates to control empirical measures for nonlinear Fokker--Planck equations with singular kernels. Their results for the periodic Keller--Segel equation \cite{ORTKS} give almost sure rates for the mollified empirical density. Carrillo, Guo and Holzinger \cite{CGH} treat several species with singularities up to the Newtonian one. Their argument combines a stopping-time comparison with relative entropy and estimates the passage from an approximate continuum equation to the limiting equation separately. Our comparison ends at the continuum equation with the same mollification as the particles.

Chen, Holzinger and J\"ungel \cite{CHJ} study fluctuations for attractive and repulsive Riesz interactions in the moderate regime. Their Theorem~1 bounds the largest deviation over labels at a fixed time, uniformly in the choice of time. Their proof separates the sampling error along independent reference paths from the effect of moving the points at which the force is evaluated. Below Coulomb strength, the mean absolute slope can remain bounded under mollification. Their Remark~2 discusses the logarithmic slope bound and an additional cutoff at the Coulomb endpoint. In our setting a first crossing of the error threshold can occur at any time, including between two refreshes.

For planar Keller--Segel dynamics, Ca\~nizares Garc\'ia and Pickl \cite{CGP} start an auxiliary mean-field evolution from an interacting configuration at an intermediate time. This gives access to a transition density even when the starting point is random. We use two starts. The current start isolates displacements created during a short interval. The earlier start allows time for diffusion before we evaluate the near force generated by an inherited displacement. Estimates for derivatives of the transition density in both its starting and landing points follow from Menozzi, Pesce and Zhang \cite{MPZ}. Section~\ref{preparations} verifies the required regularity uniformly in the mollification length and gives a direct proof of the tested estimate. In both comparisons the same Brownian partner may be sampled repeatedly.

\subsection{Hypotheses and main result}
Throughout the paper \(|\cdot|\) is the Euclidean norm. We use the induced operator norm on derivatives. A constant denoted by \(C\) may change at each occurrence. The following hypotheses concern a sequence of systems indexed by a particle count tending to infinity. Different systems may be realized on different probability spaces.

\paragraph{(A1) Force.}
There is \(A>0\) such that at all nonzero \(x,y\in\R^d\),
\begin{equation}\label{force}
 |K(x)|\le A |x|^{1-d},\qquad
 |K(x)-K(y)|\le A\,\frac{|x-y|}{\min(|x|,|y|)^d}.
\end{equation}
These inequalities make \(K\) locally Lipschitz off zero and locally integrable throughout space. They bound the force also at large distances. The value prescribed at zero does not affect \eqref{moll}. The condition permits vector fields with no potential representation.

\paragraph{(A2) Density and coupling.}
The initial density \(u_0\) is a bounded measurable probability density. Fix \(T>0\) and \(\sigma>0\). For each system take jointly measurable solutions of the integral forms of \eqref{rbm} and \eqref{mf}, with almost surely continuous trajectories and time-integrable drifts. For each \(i,t\), \(\overline X_i^\eta(t)\) has deterministic density \(u_t^\eta\). The densities are jointly measurable in time and space, are nonnegative, and satisfy a common bound
\begin{equation}\label{dens}
 \sup_{\text{systems}}\ \sup_{0\le t\le T}\|u_t^\eta\|_{L^\infty(\R^d)}\le D.
\end{equation}
For \(t>0\) let \(g_{\sigma t}(x)=(4\pi\sigma t)^{-d/2}\exp(-|x|^2/(4\sigma t))\). Assume the mild form of \eqref{pde},
\begin{equation}\label{mild}
 u_t^\eta=g_{\sigma t}*u_0-
    \int_0^t \nabla g_{\sigma(t-v)}*(u_v^\eta b_v^\eta)\dd v ,
\end{equation}
with the spatial component contraction in the last convolution and integrable terms. The equality is spatially almost everywhere for each \(t>0\). This assumption and \eqref{dens} supply the regularity of the reference drift used later. In particular, the theorem is conditional on the existence and density bounds of the solutions on the chosen time interval.

\paragraph{(A3) Batch and mollification scales.}
Along the sequence, \(N\to\infty\), \(0<\tau<T\), and
\begin{equation}\label{scale}
 p\asymp N^\rho,\qquad \tau\asymp N^{-\nu},\qquad
       0<\rho\le1,\quad \nu\ge0,\quad \eta=N^{-\beta}.
\end{equation}
Here \(\asymp\) means two-sided comparison with positive constants common to all sufficiently large members of the sequence. A fixed refresh interval strictly between 0 and \(T\) is included in \(\nu=0\). Define the exponent
\begin{equation}\label{omega}
 \omega=\min\{1,\rho+\nu\}.
\end{equation}

\begin{theorem}[Uniform trajectory estimate]\label{main}
Assume \textup{(A1)--(A3)} in dimension \(d\ge2\), with a fixed mollifier as in \eqref{moll}. First choose the smoothing exponent and then the trajectory accuracy exponent in the ranges
\begin{equation}\label{window}
 0<\beta<\frac{\omega}{d},\qquad
 0<\alpha<\frac{\omega-(d-2)\beta}{2}.
\end{equation}
For every \(\gamma>0\) there exist \(C_{\gamma,T}>0\) and \(N_0\) such that every member of the sequence with \(N\ge N_0\) satisfies
\begin{equation}\label{goal}
 \Prb\left(\sup_{0\le t\le T}\max_{1\le i\le N}
     |\widetilde X_i^\eta(t)-\overline X_i^\eta(t)|\ge N^{-\alpha}\right)
   \le C_{\gamma,T}N^{-\gamma}.
\end{equation}
The constants may depend on the fixed model data, the chosen exponents and the comparison constants of the sequence.
\end{theorem}
The probability in \eqref{goal} includes the random initial positions, Brownian paths and partitions. The inner maximum uses the same label on both sides of the comparison. Continuity on a compact interval and finiteness of the set of labels imply that the supremum is attained. Thus the event includes a trajectory which touches the threshold at just one time. Its measurability on continuous paths also follows by taking a countable dense set of times for the supremum.

\begin{corollary}[Elliptic forces]\label{examples}
In Theorem~\ref{main} one may take either of the two vector forces \(\kappa\nabla(-\Delta)^{-1}\) and \(\kappa\nabla(I-\Delta)^{-1}\), interpreted as gradients of their Green kernels, for any fixed \(\kappa\in\R\).
\end{corollary}
\begin{proof}
For \(m=0,1\) set \(K_m(0)=0\) and define, for \(x\ne0\),
\[
 K_m(x)=\kappa\int_0^\infty e^{-ms}\nabla g_s(x)\dd s .
\]
The heat kernel here has unit diffusivity. In the plane the unscreened potential is defined up to a constant and its gradient has this convergent representation. Differentiating the Gaussian gives
\[
 |\nabla g_s(x)|\le C s^{-(d+1)/2}e^{-|x|^2/(8s)},\qquad
 |D^2g_s(x)|\le C s^{-(d+2)/2}e^{-|x|^2/(8s)} .
\]
Set \(r=|x|\) and substitute \(v=r^2/(8s)\) in both integrals. The powers of \(r\) are \(r^{1-d}\) and \(r^{-d}\). The remaining gamma integrals are finite for \(d\ge2\). Dropping \(e^{-ms}\le1\) yields these bounds uniformly for \(m=0,1\), also for large \(r\). Differentiation under the integral on compact subsets away from zero is justified by the same bounds. If \(r_0=\min(|x|,|y|)\) and \(|x-y|\le r_0/2\), integrate the derivative along the segment, which stays outside the ball of radius \(r_0/2\). Otherwise the sum of the two size estimates is bounded by \(2C|\kappa|r_0^{1-d}\le4C|\kappa||x-y|r_0^{-d}\). This proves both inequalities in \eqref{force}.
\end{proof}

\begin{remark}[Interpretation of the exponents]\label{regimes}
In the plane, \(\beta\) and \(\alpha\) can be chosen independently below \(\omega/2\). In dimension three one first chooses \(\beta<\omega/3\), then \(\alpha<(\omega-\beta)/2\). For a fixed batch interval use \(\omega=\rho\). When \(\rho+\nu\ge1\), the exponents coincide with those obtained by setting \(p=N\); in that case \eqref{rbm} is exactly \eqref{full}. Equality at the bounds in \eqref{window} would remove strict margins in the sampling and stability estimates below. The statement concerns the reference dynamics at the same \(\eta\). Comparing those dynamics to a solution of \eqref{pde0} at zero mollification requires a separate continuum estimate.
\end{remark}

\section{Ideas of the proof}\label{ideas}
There are two reasons for a discrepancy between the batch trajectory and its reference. The force is sampled over finitely many partners even at the exact reference positions. Moreover, changing the position of one particle changes the argument of every force in which that particle occurs. At a critical singularity these two errors must be estimated at different stages. We describe first how a gain from refreshing enters the sampling estimate, and then how the resulting gain survives the evolution of the trajectories.

\subsection{The error at the reference positions}
During the proof we suppress \(\eta\) on the trajectories and on \(b\). Subtracting the integral forms of \eqref{rbm} and \eqref{mf} gives, with \(v\) the integration variable,
\begin{align}
 \ee_i(t)&=\int_0^t \big(I_{1,i}(v)+I_{2,i}(v)\big)\dd v, \label{basic}\\
 I_{1,i}(v)&=Q_i^vK^\eta(\widetilde X(v))-Q_i^vK^\eta(\overline X(v)),\label{I1}\\
 I_{2,i}(v)&=Q_i^vK^\eta(\overline X(v))-b_v(\overline X_i(v)).\label{I2}
\end{align}
The second quantity is centered conditional on a reference label and the partitions. The first is evaluated partly on interacting trajectories, and its conditional mean need not vanish. This distinction persists even if all the driving noises and partitions are independent at time zero.

For a fixed label \(i\), disintegrate over its reference path and the partition sequence. At time \(v\) the weight \(w_{ij}(v)\) is now fixed. If a partner \(j\) leaves and returns, both visits depend on the same reference path \(\overline X_j\). The independent contributions to the integral of \(I_{2,i}\) are indexed by \(j\), with all visits to \(j\) included in the same contribution. Write \(A_{ij}=\int_0^T w_{ij}(v)\dd v\). The sum of these weights is \(T\). If the one-time force variance is bounded by \(V\), then the variance estimate for the signed time integral is
\begin{equation}\label{varianceidea}
   V\sum_{j\ne i} A_{ij}^2\ \le\ VT\max_{j\ne i}A_{ij}.
\end{equation}
Only a bound on the same-partner second moment at one time is needed to obtain \eqref{varianceidea}. Cauchy--Schwarz controls covariances between all its different visit times.

There are two contributions to the largest partner weight. The expected weight of a fixed partner is \(T/(N-1)\). A single refresh interval can also contribute as much as \(\tau/(p-1)\). Independence of the partitions at deterministic refreshes bounds the maximum over partners by a constant times
\[
  N^{-1}+\frac{\tau}{p-1}\log(eN).
\]
Inserting this expression in \eqref{varianceidea} accounts for the two powers in \eqref{omega}. The additional logarithms arise from making one probability estimate valid for all labels and all endpoints. Refreshing increases the number of potential partners while the underlying population has only \(N-1\) other independent paths. For \(p=N\), for instance, \(A_{ij}=T/(N-1)\) holds exactly at every refresh speed.

Mollification changes the second moment in \eqref{varianceidea}. For a bounded reference density, the contribution of the annulus \(\eta\le|z|\le1\) to the second moment of the force has order at most
\begin{equation}\label{radialidea}
   \int_\eta^1 r^{2(1-d)}r^{d-1}\dd r
   =\begin{cases}
     |\log\eta|,&d=2,\\
     (\eta^{2-d}-1)/(d-2),&d>2.
   \end{cases}
\end{equation}
The core contributes \(O(\eta^{2-d})\). Thus the square root in a variance estimate yields the power \(N^{-(\omega-(d-2)\beta)/2}\), up to logarithms. A second, linear term in Bernstein's inequality involves the supremum \(\eta^{1-d}\) of the force. The condition \(d\beta<\omega\) makes that linear term smaller than the square-root term in algebraic order. Section~\ref{lln} will keep both terms, including the cost of interpolation between observation times.

\subsection{A recent displacement and an inherited displacement}
Let \(E(t)=\max_i|\ee_i(t)|\). As long as \(E\le\eta\), the difference in \eqref{I1} can be estimated by multiplying \(E\) by a positive batch average of a mollified slope. A local upper bound for the slope is \(C(|z|+\eta)^{-d}\). Its mean on a bounded density has an annular contribution of order at most
\[
   \int_\eta^1 r^{-d}r^{d-1}\dd r=|\log\eta|.
\]
For a Newtonian force and a density positive near the tagged point this growth occurs for the absolute slope. In particular a direct application of this estimate over the full interval gives an amplification bounded only by \(\exp(C T|\log\eta|)\). With \(\eta=N^{-\beta}\), this is \(N^{CT\beta}\). Such a loss can exhaust the difference between the sampling exponent and \(\alpha\) near the upper edge of \eqref{window}.

To determine which displacement is being multiplied by that slope, restart the deterministic mean-field drift from the current interacting locations at a time \(s\). Write \(Z^s_i(v)\) for the resulting trajectory for \(v\ge s\), using the subsequent Brownian increments of label \(i\). Then
\begin{equation}\label{forkidea}
 \ee_i(v)=\big(\widetilde X_i(v)-Z_i^s(v)\big)
             +\big(Z_i^s(v)-\overline X_i(v)\big).
\end{equation}
At \(v=s\) the first term is zero and the second is \(\ee_i(s)\). The second difference evolves under the same deterministic drift on both trajectories. A time-integrable Lipschitz bound for that drift therefore propagates its initial size. The force exerted by the corresponding displaced partner is a different quantity: evaluating a singular pair force on the two paths still requires a separate estimate. This is where the diffusion time after the restart is used.

Put \(L_N=\log(eN)\) and introduce a deterministic time mesh and an auxiliary spatial radius,
\begin{equation}\label{delta}
  \delta=L_N^{-2},\qquad R=\delta^{(d+1)/2}=L_N^{-(d+1)}.
\end{equation}
The batch schedule in \eqref{rbm} is unchanged. For example, a single batch can be in force at both ends of a proof interval, and several refreshes can also occur inside that interval. Split \(K^\eta=H+F\), where \(H\) is its part inside distance \(2R\), cut off smoothly, and \(F\) is the remainder. For the far force the slope is capped at radius \(R\); the bound on its mean is \(O(1+|\log R|)\). Even if paid on the whole accumulated error, this costs just a power of \(L_N\) over the entire time horizon.

The near force has very small spatial mass. In fact \(\|H\|_{L^1}\le CR\). Let \(s\) be the start of the \emph{previous} interval, and test the conditional near force during the current interval. The elapsed diffusion time \(h\) lies between \(\delta\) and \(2\delta\). A spatial increment in a diffusion density of elapsed time \(h\) costs \(C h^{-(d+1)/2}\) in supremum norm. Moving the derivative from the near force to that density gives
\begin{equation}\label{keygain}
 \|H\|_{L^1} h^{-(d+1)/2}
       \le C R h^{-(d+1)/2}\le C .
\end{equation}
Consequently the \emph{conditional mean} near-force error inherited from \(s\) has an \(O(\delta)\) coefficient after integration over the current interval. The centered remainder is estimated by conditional sampling. One cannot apply \eqref{keygain} with a positive uniform lower bound on \(h\) for the trajectory restarted at the beginning of the current interval. For that trajectory an absolute slope estimate is sufficient, since it is charged only to displacements recently created.

\subsection{Closing the argument}
The proof uses an auxiliary power \(q\) satisfying
\begin{equation}\label{qmargin}
  \max\{\alpha,\beta\}<q<\frac{\omega-(d-2)\beta}{2}.
\end{equation}
The first inequality leaves room to close at the requested accuracy and to stay inside the mollification core during the comparison. The existence of such a \(q\) follows directly from \eqref{window}: \(2\beta<\omega-(d-2)\beta\) is exactly \(d\beta<\omega\).

On one good event the integrated force sampling error and the centered near-force error from the earlier restart are \(O(N^{-q})\) on every partial proof interval. On the same event the integral of the positive near-slope envelope is \(O(\delta(1+|\log\eta|))\). This last quantity is only \(O(L_N^{-1})\). It multiplies a recent displacement, however, so it can be absorbed as a small coefficient in a two-interval recursion. It is important here that \(O(L_N^{-1})\) never stands alone as an error in the position.

For the resulting recursion only three coefficients are accumulated by multiplication: the far-slope integral, the conditional near-force mean in \eqref{keygain}, and the time integral of the reference drift's Lipschitz constant. Their respective sums over the mesh have orders \(O_T(1+\log L_N)\), \(O_T(1)\), and \(O_T(1)\). The number of additive sampling errors is at most \(1+T/\delta\). Thus after all intervals the order is bounded by \(C_T N^{-q} L_N^{C_T}\), which is smaller than both \(N^{-\alpha}\) and \(\eta\). Section~\ref{conv} proves this bound first up to an arbitrary endpoint at which the error has stayed below \(\eta\). Continuity then removes this restriction.

The argument uses two kinds of centering. The first subtracts the mean-field force evaluated at a reference label as in \eqref{I2}. The second subtracts the conditional mean near force of paths issued from possibly dependent interacting positions. Section~\ref{lln} proves a time-integrated law of large numbers for both. Section~\ref{conv} estimates the conditional mean left by the second centering and proves the trajectory comparison.

\section{Law of large numbers for integrated batch observables}\label{lln}
We now construct the event on which all pathwise comparisons will be made. We first keep the scalar observable general. This permits exactly the same endpoint argument to be used for a coordinate of the force, for a centered difference after a restart, and for either of two positive slope bounds.

\paragraph{Time spent with a single partner.}
Set \(M_\tau=\lceil T/\tau\rceil\) and denote the length of the \(n\)-th refresh interval inside \([0,T]\) by \(\lambda_n=\min(\tau,T-n\tau)\), \(0\le n<M_\tau\). For \(i\ne j\) define the measure on time
\begin{equation}\label{partnermeasure}
  \mu_{ij}(\dd v)=w_{ij}(v)\dd v,\qquad
  A_{ij}=\mu_{ij}([0,T])
    =\frac{1}{p-1}\sum_{n=0}^{M_\tau-1}\lambda_n
                         \ind_{\{j\in B_{n\tau}(i)\}} .
\end{equation}
We use the same notation with zero mass if \(i=j\). For each realized partition sequence,
\begin{equation}\label{rowsum}
  \sum_j\mu_{ij}(\dd v)=\dd v,\qquad \sum_j A_{ij}=T,\qquad
  0\le A_{ij}\le \frac{T}{p-1}.
\end{equation}
In particular the weights already include the divisor \(p-1\). There is no further normalization in the time integral.

\begin{lemma}[Partner occupation]\label{occupation}
For every \(x>0\),
\begin{equation}\label{occexact}
 \Prb\left(\max_{i\ne j} A_{ij}>
     \frac{(e-1)T}{N-1}+\frac{\tau x}{p-1}\right)
   \le N(N-1)e^{-x}.
\end{equation}
Consequently for any \(\gamma>0\) the event
\begin{equation}\label{partitionevent}
 \mathcal P_N=\{\max_{i\ne j} A_{ij}\le a_N^*\},
 \qquad a_N^*=C_{\gamma,T} L_N N^{-\omega}
\end{equation}
has complement of probability at most \(N^{-\gamma}\) for all sufficiently large \(N\).
\end{lemma}
\begin{proof}
Fix distinct \(i,j\). The rank of \(j\) in the permutation, given the rank of \(i\), is uniform over \(N-1\) places, of which \(p-1\) lie in the same batch. Thus \(J_n=\ind_{\{j\in B_{n\tau}(i)\}}\) are independent Bernoulli variables of parameter \(\pi=(p-1)/(N-1)\) as \(n\) varies. With \(a_n=\lambda_n/\tau\in(0,1]\), direct multiplication of their moment generating functions gives
\[
 \E\exp\left(\sum_n a_nJ_n\right)
   =\prod_n [1+\pi(e^{a_n}-1)]
   \le \exp\left(\pi(e-1)\sum_n a_n\right)
   =\exp\big(\pi(e-1)T/\tau\big).
\]
Here \(e^a-1\le(e-1)a\) for \(0\le a\le1\). Exponential Markov at level \(\pi(e-1)T/\tau+x\) proves the one-pair bound \(e^{-x}\). Multiplication by \(\tau/(p-1)\) restores \eqref{partnermeasure}. Summation over the ordered pairs proves \eqref{occexact}. Choose \(x=(\gamma+3)L_N\). Since \(p\ge2\), \(1/(p-1)\le2/p\). Using \eqref{scale} gives \eqref{partitionevent}, including the last shortened interval.
\end{proof}

\paragraph{Conditional concentration at a deterministic endpoint.}
We give the conditional estimate with the information to be fixed represented by a sigma-field \(\G\). In the applications this information is a measurable function of independent random inputs. Integrating a partner variable with its own path law gives a jointly measurable centering in time. Conditioning below can equivalently be read as first fixing these inputs and then integrating the other factors of a product probability measure.

\begin{lemma}[One integral per label]\label{bern}
Fix \(i\), a deterministic interval \(I\subset[0,T]\), and a sigma-field \(\G\) which fixes the partitions. Suppose that conditional on \(\G\) the measurable processes \(h_j(v)\), \(j\ne i\), are independent across \(j\) on \(I\). Suppose for almost all \(v\in I\) they satisfy
\[
 \E[h_j(v)\mid\G]=0,\qquad |h_j(v)|\le B,\qquad
                      \E[h_j(v)^2\mid\G]\le V .
\]
On a \(\G\)-measurable event where all \(A_{ij}\le a\), the conditional probability of
\begin{equation}\label{bernlevel}
 \left|\sum_{j\ne i}\int_I h_j(v)\,\mu_{ij}(\dd v)\right|
                  >2\sqrt{VTa x}+2B a x
\end{equation}
is at most \(2e^{-x}\), for every \(x>0\).
\end{lemma}
\begin{proof}
Let \(m_j=\mu_{ij}(I)\) and \(Y_j=\int_I h_j\dd\mu_{ij}\). If \(m_j=0\) the integral is zero. Otherwise \(\mu_{ij}|_I/m_j\) is a probability measure. Conditional Fubini, followed by Jensen's inequality for this probability measure, gives
\[
 \E[Y_j\mid\G]=0,\qquad |Y_j|\le Bm_j,\qquad
 \E[Y_j^2\mid\G]\le m_j\int_I \E[h_j(v)^2\mid\G]\dd\mu_{ij}(v)
                 \le V m_j^2.
\]
We have \(m_j\le a\) and \(\sum_jm_j=|I|\). Hence \(\sum_j \E[Y_j^2\mid\G]\le Va|I|\le VaT\). The \(Y_j\) are independent conditionally because each depends on one partner path and on the fixed weights. In particular no time independence was used in the second-moment bound.

For completeness let \(b=Ba\) and \(v_0=VaT\). For \(|\lambda|b<3\) the centered expansion of the conditional exponential moment of \(Y_j\) yields
\[
 \E[e^{\lambda Y_j}\mid\G]
 \le 1+\frac{\lambda^2\,\E[Y_j^2\mid\G]}{2(1-|\lambda|b/3)}.
\]
Indeed \(|Y_j|^l\le b^{l-2}Y_j^2\) for \(l\ge2\), and \(l!\ge2\cdot3^{l-2}\). Multiplying over partners and applying \(1+z\le e^z\) gives the same exponential majorant with variance \(v_0\) in the numerator of its logarithm. At a positive level \(u\) take \(\lambda=u/(v_0+bu/3)\) in exponential Markov. Applying the estimate also to the negatives gives the bound
\(2\exp[-u^2/(2(v_0+bu/3))]\). With \(u=2\sqrt{v_0x}+2bx\) this implies \eqref{bernlevel}. If the conditional variance vanishes, the centered sum vanishes as well.
\end{proof}

\paragraph{From one endpoint to a whole proof interval.}
Let \(m=\lceil T/\delta\rceil\), \(t_k=\min(k\delta,T)\) for \(0\le k\le m\), and \(J_k=[t_k,t_{k+1}]\). On \(J_k\) consider the signed primitive
\[
 P_i^k(t)=\sum_{j\ne i}\int_{t_k}^t h_j(v)\,\mu_{ij}(\dd v).
\]
It is continuous even though the partition in the integrand is piecewise constant. On the given bound on \(h_j\), \eqref{rowsum} implies
\begin{equation}\label{interp}
     |P_i^k(t)-P_i^k(t')|\le B|t-t'|\qquad(t,t'\in J_k).
\end{equation}
Choose as test times the two endpoints of \(J_k\) and the multiples of \(N^{-2}\) in it. The largest gap is at most \(N^{-2}\). For each time in \(J_k\) one test time in that interval lies within \(N^{-2}\). If the whole interval is shorter than the test spacing, its two endpoints still suffice.

\begin{lemma}[Simultaneous prefixes]\label{prefix}
Suppose Lemma~\ref{bern} applies on each \(J_k\) with the same deterministic bounds \(B,V\), allowing \(\G\) to depend on \(i,k\). Assume each such \(\G\) contains \(\mathcal P_N\). For any prescribed \(\gamma>0\), except on a set of probability \(C_{\gamma,T}N^{-\gamma}\),
\begin{equation}\label{thresh}
 \max_{i,k}\sup_{t\in J_k}|P_i^k(t)|
 \le C_{\gamma,T}\!\left(\sqrt{V N^{-\omega} L_N^2}
                   +B N^{-\omega}L_N^2+B N^{-2}\right).
\end{equation}
The same conclusion holds for a fixed finite collection of choices of observable and for coordinate tests on vector forces, with the respective \(B,V\).
\end{lemma}
\begin{proof}
For each deterministic test time use Lemma~\ref{bern} on \(I=[t_k,t]\) with \(a=a_N^*\). Multiply the conditional probability by \(\ind_{\mathcal P_N}\) and integrate. Thus the bound on \(\mathcal P_N\) holds with the same exponent for all tests, even though their conditioning data differ. The number of tests is bounded by
\[
  N\,m\,(\lfloor TN^2\rfloor+3)\le C_T N^4
\]
eventually, since \(m\le1+TL_N^2\le C_T N\). Use \(x=(\gamma+6)L_N\). A finite union of the failures has probability \(O_{\gamma,T}(N^{-\gamma})\). Insert \(a_N^*\) in \eqref{bernlevel} and add the deterministic interpolation cost from \eqref{interp}. Finally include \(\mathcal P_N^c\) once. Uniform bounds for subintervals with two variable endpoints follow by subtracting two prefixes, at the cost of a factor two.
\end{proof}

\paragraph{Sizes of the force and of its local slopes.}
Fix a smooth function \(\vartheta\) equal to one on the unit ball, supported in the ball of radius two and taking values in \([0,1]\). For definiteness it may be radial. Put
\begin{equation}\label{HF}
  H(z)=\vartheta(z/R)K^\eta(z),\qquad F(z)=K^\eta(z)-H(z).
\end{equation}
A local slope at \(z\) must bound changes in a neighborhood of the \emph{reference} separation, even when the particular displacement in that neighborhood is random. The bounds below are deterministic and apply to every perturbation in the indicated ball.

\begin{lemma}[Size, mass, and local slopes]\label{sizes}
For \(0<\eta\le1\) the smoothed force satisfies
\begin{equation}\label{smoothbounds}
 |K^\eta(z)|\le C(|z|+\eta)^{1-d},\qquad
 \|DK^\eta(z)\|\le C(|z|+\eta)^{-d}.
\end{equation}
For each fixed \(c_0\ge1\), if \((c_0+2)\eta\le R/4\) and \(R\le1\), then
\begin{align}
 \|H\|_{L^1}&\le CR,& \|H\|_\infty+\|K^\eta\|_\infty&\le C\eta^{1-d},\label{nearL1}\\
 \sup_{|z'-z|\le c_0\eta}\|DH(z')\|&\le C_{c_0}G_\eta(z),&
 \sup_{|z'-z|\le c_0\eta}\|DF(z')\|&\le C_{c_0}G_R(z),\label{env}
\end{align}
where \(G_a(z)=1+(|z|+a)^{-d}\) for \(a>0\).
\end{lemma}
\begin{proof}
For \(|z|\le2\eta\), use \(\|\varphi_\eta\|_\infty\le C\eta^{-d}\) and integrate \(|y|^{1-d}\) on \(|y|\le3\eta\). The result is \(C\eta^{1-d}\). Differentiating the mollifier gives \(C\eta^{-d-1}\int_{|y|\le3\eta}|y|^{1-d}\dd y\le C\eta^{-d}\). For \(|z|>2\eta\), all displacements entering the convolution have length at least \(|z|/2\). The first inequality of \eqref{force} gives the size estimate. To bound the derivative, take a difference quotient with increment smaller than \(|z|/4\) and use the second inequality of \eqref{force} inside the convolution. Let the increment tend to zero to obtain \eqref{smoothbounds}.

The integral of the size bound on the ball of radius \(2R\) is at most a constant times \(\int_0^{2R}(r+\eta)^{1-d}r^{d-1}\dd r\le2R\). Differentiating the cutoff on its annulus \(R\le|z'|\le2R\) contributes \(C R^{-1}R^{1-d}=C R^{-d}\). On \(|z|\le 2(c_0+1)\eta\), the bound for \(DH\) follows from the \(\eta^{-d}\) bound, since \(|z|+\eta\) is comparable to \(\eta\). Outside that ball, any point \(z'\) in the specified neighborhood is separated from zero by a constant times \(|z|\), and the cutoff contribution, if present, is also bounded by \(C_{c_0}|z|^{-d}\).

For \(DF\), inside \(|z|\le R/2\) every allowed \(z'\) is in the region where \(F\) vanishes. For \(R/2<|z|<4R\), both terms of the derivative are \(O(R^{-d})\) when nonzero. Beyond \(4R\) we use the outer bound on \(DK^\eta\). These three regions give the last assertion of \eqref{env}.
\end{proof}

Let \(u\) be any probability density bounded by \(D\). The estimates needed for concentration at \(\overline X_i=x\) are uniform in \(x\). Write
\[
 M_d(\eta)=
 \begin{cases}
     1+|\log\eta|,&d=2,\\
     \eta^{2-d},&d>2.
 \end{cases}
\]
Uniformly for \(0<a,\eta\le1\),
\begin{align}
 \int |K^\eta(x-y)|^2 u(y)\dd y&\le C M_d(\eta),&
              \int_{\R^d}|H(z)|^2\dd z&\le C M_d(\eta),\label{forcemom}\\
 \int G_a(x-y)u(y)\dd y&\le C(1+|\log a|),&
 \int G_a(x-y)^2u(y)\dd y&\le C a^{-d}.\label{slopemom}
\end{align}
For the first inequality in \eqref{forcemom}, split at radii \(\eta\) and one. The inner part is \(O(\eta^d\eta^{2-2d})\), the annular part is bounded by \eqref{radialidea}, and the tail uses unit mass. The unweighted integral of \(|H|^2\) has support in \(|z|\le2R\le2\), so the corresponding outer annulus has bounded volume. In \eqref{slopemom} the inner contributions to the first and second integrals are \(O(1)\) and \(O(a^{-d})\). The middle contributions are bounded by constants times \(\int_a^1 r^{-1}\dd r\) and \(\int_a^1 r^{-d-1}\dd r\), respectively. The tail again uses unit mass. Subtracting a mean preserves the upper bound on the variance and at most doubles the size bound.

\paragraph{Three estimates along the reference paths.}
For a scalar or vector \(G\) put \(m_v^G(x)=\int G(x-y)u_v^\eta(y)\dd y\). For a label \(i\), a block \(J_k\) and \(t\in J_k\), define
\begin{equation}\label{refprim}
 P_i^k(G;t)=\int_{t_k}^t
     \left[Q_i^vG(\overline X(v))-m_v^G(\overline X_i(v))\right]\dd v.
\end{equation}
The three choices are \(G=K^\eta,G_\eta,G_R\). For \eqref{refprim} the conditioning data consist of all partitions and the entire reference path of \(i\). Other reference paths are conditionally independent and their one-time densities are \(u_v^\eta\). Hence taking \(h_j(v)=G(\overline X_i(v)-\overline X_j(v))-m_v^G(\overline X_i(v))\) implements exactly the centering required in Lemma~\ref{bern}.

\begin{proposition}[Reference accuracy]\label{refaccuracy}
Choose \(q\) as in \eqref{qmargin}. For each \(\gamma>0\), outside a set of probability \(C_{\gamma,T}N^{-\gamma}\), for all labels, blocks and endpoints, for sufficiently large \(N\),
\begin{align}
  |P_i^k(K^\eta;t)|&\le\sqrt d\,N^{-q},\label{refF}\\
  |P_i^k(G_a;t)|&\le\delta,\qquad a=\eta,R. \label{refG}
\end{align}
In particular
\begin{equation}\label{positiverow}
 \int_{t_k}^t Q_i^vG_a(\overline X(v))\dd v
                       \le C_T\delta(1+|\log a|).
\end{equation}
\end{proposition}
\begin{proof}
For \(K^\eta\) use \eqref{thresh} on each coordinate with \(V=C M_d(\eta)\) and \(B=C\eta^{1-d}\). To check the powers explicitly, in every dimension
\(M_d(N^{-\beta})\le C L_N N^{(d-2)\beta}\). The three terms of \eqref{thresh}, up to constants, are bounded by
\[
 L_N^{3/2}N^{-(\omega-(d-2)\beta)/2},\qquad
 L_N^2 N^{-(\omega-(d-1)\beta)},\qquad
 N^{-(2-(d-1)\beta)} .
\]
Each is \(o(N^{-q})\). For the second, subtract the square-root exponent from its exponent: the difference is \((\omega-d\beta)/2>0\). The interpolation exponent is still larger since \(\omega\le1\). Taking the Euclidean norm accounts for the factor \(\sqrt d\).

For each slope observable \eqref{slopemom} gives \(V\le C a^{-d}\) and \(B\le C a^{-d}\). The larger of these bounds for \(a=\eta,R\) occurs at \(\eta\) eventually, since \(R=L_N^{-(d+1)}\) and \(\beta>0\). At \(a=\eta\) the three terms are bounded by
\[
 C L_N N^{-(\omega-d\beta)/2},\qquad
 C L_N^2 N^{-(\omega-d\beta)},\qquad
 C N^{-(2-d\beta)} .
\]
They are \(o(\delta)\) by \(d\beta<\omega\). Restore the conditional mean in \eqref{refprim} and apply \eqref{slopemom} on an interval of length at most \(\delta\) to obtain \eqref{positiverow}. This last step estimates an integral of a positive slope. The signed force estimate \eqref{refF} bounds the norm after integration.
\end{proof}

\paragraph{Centering after a restart.}
For a proof time \(s\), define \(Z_i^s\) by
\begin{equation}\label{restart}
 Z_i^s(v)=\widetilde X_i(s)+
   \int_s^v b_r(Z_i^s(r))\dd r+\sqrt{2\sigma}\big(W_i(v)-W_i(s)\big),
 \qquad s\le v\le T .
\end{equation}
At fixed \(\eta\), the drift has a finite global Lipschitz bound by \eqref{smoothbounds}. After subtracting the noise path, Picard iteration yields a unique solution, jointly measurable in its starting point and the subsequent increments. The same construction for the coupled finite system, on successive refresh intervals, makes \(\widetilde X(s)\) a function of its inputs up to \(s\). In particular conditioning can be performed before evaluating any future interacting position.

On \(J_k\), \(k\ge1\), set \(s=t_{k-1}\). For \(j\ne i\) put
\[
 h^s_{ij}(v)=H(Z_i^s(v)-Z_j^s(v))
             -H(\overline X_i(v)-\overline X_j(v)).
\]
Let \(\G_i^s\) be generated by the initial positions, all Brownian histories through \(s\), all partitions, and the future Brownian increments of label \(i\) through \(T\). Given these data, the two initial positions \(\widetilde X_j(s),\overline X_j(s)\) for each partner are fixed. Their two future paths are functions of this fixed pair and a single future Brownian path for that partner. Both tagged paths are fixed. Define \(m_{ij}^s(v)=\E[h^s_{ij}(v)\mid\G_i^s]\) using integration against the future noise law of \(j\). This definition also applies when the same partition is active before and after \(s\).

\begin{proposition}[Restart accuracy]\label{restartaccuracy}
For \(q\) in \eqref{qmargin} and any \(\gamma>0\), outside a set of probability \(C_{\gamma,T}N^{-\gamma}\), simultaneously for every label \(i\), block \(1\le k<m\) and endpoint \(t\in J_k\),
\begin{equation}\label{centrestart}
 \left|\sum_{j\ne i}\int_{t_k}^t
             [h^s_{ij}(v)-m_{ij}^s(v)]\,\mu_{ij}(\dd v)\right|
       \le \sqrt d\,N^{-q}
\end{equation}
for sufficiently large \(N\).
\end{proposition}
\begin{proof}
The bracketed processes are centered and independent across \(j\) conditional on \(\G_i^s\). The two paths appearing in one difference are generally dependent. The pointwise square bound \(|a-b|^2\le2|a|^2+2|b|^2\) is sufficient to control that dependence. For the deterministic drift \(b\), the transition law after elapsed time \(h\) has a density bounded by \(C_T h^{-d/2}\) for \(0<h\le h_0\), uniformly in the initial point and \(\eta\); this analytic statement is proved in Lemma~\ref{transition} below using only (A1) and (A2). On the present interval \(\delta\le v-s\le2\delta\le h_0\) eventually. Hence for either of the two partner continuations, with \(a\) the appropriate tagged position,
\[
  \E\!\left[|H(a-Z_j^s(v))|^2\mid\G_i^s\right]
       \le C_T\delta^{-d/2}\int |H(z)|^2\dd z .
\]
For the reference continuation the expression is identical with the starting point replaced. The conditional centering can only decrease the second moment. By \eqref{nearL1} and \eqref{forcemom} we can therefore use
\[
  V=C_T\delta^{-d/2}M_d(\eta),\qquad B=C\eta^{1-d}
\]
in Lemma~\ref{prefix}. The square-root term for the reference force in Proposition~\ref{refaccuracy} is multiplied by \(\delta^{-d/4}=L_N^{d/2}\); the strict gap in \eqref{qmargin} absorbs this fixed power of the logarithm. The supremum and interpolation terms are unchanged in order. Apply the result to all coordinates to conclude \eqref{centrestart}.
\end{proof}
\paragraph{The exceptional set.}
We record the event in a form that can be used without choosing new thresholds during the pathwise proof. For a family of reference primitives \eqref{refprim}, write
\[
 \|P(G)\|_*=\max_{i,\,0\le k<m}\ \sup_{t\in J_k}|P_i^k(G;t)|.
\]
For the centered restarted primitive on the left of \eqref{centrestart}, denote the analogous maximum, restricted to \(1\le k<m\), by \(S_H\) (zero if there is no such block). Define
\begin{align*}
 \mathcal A_N^c={}&
  \{\|P(K^\eta)\|_*>\sqrt d\,N^{-q}\}
   \ \cup\ \{S_H>\sqrt d\,N^{-q}\}\\
 &{}\cup\{\|P(G_\eta)\|_*>\delta\}
   \ \cup\ \{\|P(G_R)\|_*>\delta\}.
\end{align*}
All four suprema are measurable: within each deterministic block the integrands are bounded at fixed \(N\), so continuous primitives can be tested on a countable dense subset. The time-integrated partner occupation event was used to bound these four failures and need not be imposed again. Propositions~\ref{refaccuracy} and \ref{restartaccuracy} give
\begin{equation}\label{probA}
             \Prb(\mathcal A_N^c)\le C_{\gamma,T}N^{-\gamma}.
\end{equation}
Every random-time evaluation below is obtained by applying a simultaneous endpoint estimate on a path in \(\mathcal A_N\). In particular the conditioning just used will never be repeated at a first hitting time.

\section{Convergence in probability}\label{conv}
We prove Theorem~\ref{main}. The event constructed in Section~\ref{lln} controls fluctuations around conditional means. We first obtain the regularity of the continuum drift and the short-time law needed to evaluate those means. Both estimates will be uniform in the member of the sequence.

\subsection{Preparations}\label{preparations}
In the next lemmas \(\eta\le1\) and \(b=b^\eta\). Bounds for finitely many smaller particle counts are immaterial. The spatial essential suprema are taken with respect to Lebesgue measure. Fix the time horizon \(T\).

\begin{lemma}[Regularity of the deterministic drift]\label{regular}
There is \(C_T\) independent of \(\eta\) such that
\begin{equation}\label{lbound}
 \|b_t\|_\infty\le C_T,\qquad
 |b_t(x)-b_t(x')|\le \ell(t)|x-x'|,
 \qquad \ell(t)=C_T(1+t^{-1/4}),\quad 0<t\le T .
\end{equation}
The first bound holds also at \(t=0\). In particular \(\int_0^T\ell(t)\dd t<\infty\), and the supremum of its integral on intervals of length at most \(h\) tends to zero as \(h\downarrow0\).
\end{lemma}
\begin{proof}
Convolve the first estimate in \eqref{smoothbounds} against \(u_t^\eta\). On the unit ball use the density bound and \(\int_0^1 r^{1-d}r^{d-1}\dd r=1\). On its complement the force is bounded, so unit mass suffices. This proves the first assertion and bounds the flux \(b_tu_t^\eta\) in \(L^\infty\).

We next use the heat in the mild equation. For \(j=0,1\), \(w>0\), and a spatial shift \(a\), the Gaussian and its derivatives give
\begin{align}
 \|D^j g_{\sigma w}(\cdot+a)-D^j g_{\sigma w}\|_{L^1}
 &\le C\min\{w^{-j/2},\,|a|w^{-(j+1)/2}\} \notag\\
 &\le C |a|^{1/2}w^{-j/2-1/4}. \label{heatinc}
\end{align}
The first estimate follows by the triangle inequality and integration of the next derivative on a line segment. The second uses the geometric mean of the two bounds. In \eqref{mild}, the initial datum is bounded and the flux has just been bounded. Using \(j=0\) on the initial term and \(j=1\) on the flux yields a representative with
\begin{align}
 [u_t^\eta]_{C^{1/2}}
 &\le C\|u_0\|_\infty t^{-1/4}
       +C\sup_{v\le T}\|u_v^\eta b_v\|_\infty
                    \int_0^t(t-v)^{-3/4}\dd v \notag\\
 &\le C_T(1+t^{-1/4}). \label{densityholder}
\end{align}
The bracket denotes the supremum of the spatial increment divided by the square root of the distance. The power \(3/4\) is integrable at the upper limit of the time integral.

To estimate a derivative of \(b_t\), multiply \(K^\eta\) by the unit-scale cutoff \(\vartheta\) used in \eqref{HF}, and differentiate its convolution with this representative of \(u_t^\eta\). Every component of \(D(\vartheta K^\eta)\) has integral zero since \(\vartheta K^\eta\) is smooth and compactly supported. Thus the inner contribution to a derivative is a component of
\begin{equation}\label{cancel}
 \int_{\R^d} D(\vartheta K^\eta)(z)
              [u_t^\eta(x-z)-u_t^\eta(x)]\dd z .
\end{equation}
On the unit ball its norm is bounded by
\[
 C[u_t^\eta]_{C^{1/2}}
       \int_0^1(r+\eta)^{-d}r^{1/2}r^{d-1}\dd r
 \le C[u_t^\eta]_{C^{1/2}}\int_0^1 r^{-1/2}\dd r .
\]
On the cutoff annulus use \eqref{smoothbounds} and the density bound. The derivative of \((1-\vartheta)K^\eta\) is uniformly bounded and its convolution is controlled by mass one. At each fixed \(\eta\), differentiation under the integral for the outer part follows by bounded difference quotients. The resulting drift has the claimed Lipschitz bound. Finally, for an interval of length \(h\), integrating the explicit majorant in \eqref{lbound} gives at most \(C_T(h+\tfrac43 h^{3/4})\). This tends to zero uniformly in the initial time.
\end{proof}
The cancellation in \eqref{cancel} is available for the convolution against the continuum density. The empirical positive slope in \eqref{positiverow} contains an absolute value before averaging. Subtracting a local density from that average would change the object to be estimated. The two Lipschitz estimates in the proof thus concern different quantities.

For \(0\le s<v\le T\), denote by \(P_{s,v}(x,\dd y)\) the transition law for the deterministic drift \(b\) from \(x\) at time \(s\). The dependence on \(\eta\) is suppressed. Two solutions from \(x,x'\), driven by the same Brownian increments, obey
\begin{equation}\label{flow}
 |Y^x(v)-Y^{x'}(v)|\le \exp\left(\int_s^v\ell(r)\dd r\right)|x-x'|.
\end{equation}
Indeed, the difference equation contains only \(\int_s^v[b_r(Y^x(r))-b_r(Y^{x'}(r))]\dd r\). Integral Gr\"onwall with \eqref{lbound} proves \eqref{flow}. It holds also for the continuations from a pair of fixed starting positions after conditioning.

\begin{lemma}[Short-time transition bounds]\label{transition}
There exist \(h_0,C_T>0\), independent of \(\eta\) and \(s\), such that for \(0<h=v-s\le h_0\) the transition law has a density \(p_{s,v}(x,\cdot)\) satisfying
\begin{align}
 \|p_{s,v}(x,\cdot)\|_\infty&\le C_T h^{-d/2},\label{upper}\\
 \|p_{s,v}(x,\cdot)-p_{s,v}(x',\cdot-a)\|_\infty
    &\le C_T(|x-x'|+|a|)h^{-(d+1)/2}.\label{joint}
\end{align}
Both inequalities are in spatial essential supremum. In particular they apply to translated integrable test functions, with no derivative required of the test function.
\end{lemma}
\begin{proof}
We give the heat-kernel argument since it identifies the power of elapsed time used later. Write \(g_w^\sigma=g_{\sigma w}\). For an additional heat time \(e>0\) let
\[
 p^e_{s,v}(x,y)=\int g_e^\sigma(y-z)P_{s,v}(x,\dd z).
\]
Testing the diffusion with the smooth function
\((r,z)\mapsto g_{e+v-r}^\sigma(y-z)\), the time derivative cancels \(\sigma\Delta_z\). It\^o's formula and expectation yield
\begin{align}
 p^e_{s,v}(x,y)&=g_{e+h}^\sigma(y-x)
       -\int_s^v\int \nabla g_{e+v-r}^\sigma(y-z)\cdot b_r(z)
                                      P_{s,r}(x,\dd z)\dd r. \label{dh}
\end{align}
At fixed \(e>0\) the test derivatives are bounded and \(b\) is bounded, so all terms are integrable. The free bounds used below follow by differentiating \(g^\sigma_w\) explicitly,
\begin{align}
 \|D^j g^\sigma_w\|_\infty&\le Cw^{-(d+j)/2}\quad(j=0,1,2), \notag\\
 |\nabla g^\sigma_w(z)|&\le Cw^{-1/2}g^\sigma_{2w}(z),&
 \|\nabla g^\sigma_w\|_1&\le Cw^{-1/2}. \label{gtests}
\end{align}

\emph{The upper bound.}
Choose a short horizon \(h_0\le1\) and temporarily restrict the extra heat time to \(e\ge e_0>0\). The supremum \(U\) of \(h^{d/2}\|p^e_{s,s+h}(x,\cdot)\|_\infty\) over all these tests, \(x,s,\eta\), \(s+h\le T\) and \(0<h\le h_0\) is finite by \(\|g_{e_0}^\sigma\|_\infty\). We improve this bound independently of \(e_0\). On \(r\in[s,s+h/2]\), use \(\|\nabla g_{e+v-r}^\sigma\|_\infty\le C h^{-(d+1)/2}\) and total mass one in \eqref{dh}. Its integral is at most \(C\|b\|_\infty h^{-(d-1)/2}\). On the other half put \(w=e+v-r\); the pointwise gradient estimate in \eqref{gtests} gives
\[
 \left|\int\nabla g^\sigma_w(y-z)\cdot b_r(z)P_{s,r}(x,\dd z)\right|
 \le C\|b\|_\infty(v-r)^{-1/2}\,p^{2w}_{s,r}(x,y).
\]
Since \(2w\ge e_0\) and \(r-s\ge h/2\), the last density is bounded by \(2^{d/2} U h^{-d/2}\). Multiplying \eqref{dh} by \(h^{d/2}\), integrating in \(r\) and taking the supremum gives
\[
 U\le C+C\|b\|_\infty\sqrt{h_0}
            +C\|b\|_\infty\sqrt{h_0}\,U .
\]
Choose \(h_0\) small enough to absorb the last term. The resulting bound is uniform as \(e_0\downarrow0\). For any nonnegative continuous compactly supported \(\psi\), test \(p^e\) against \(\psi\) and let \(e\downarrow0\). The resulting domination of \(P_{s,v}(x,\dd y)\) by \(C h^{-d/2}\dd y\) gives \eqref{upper}.

\emph{The joint increment.}
Fix \(s,x,x',a\), and put \(D_* = |x-x'|+|a|\). For \(D_*=0\) the difference vanishes. Otherwise let \(M\) be the supremum of
\[
 \frac{(r-s)^{(d+1)/2}}{D_*}
 \|p_{s,r}(x,\cdot)-p_{s,r}(x',\cdot-a)\|_\infty
\]
over \(s<r\le\min(T,s+h_0)\), for a fixed system. By \eqref{upper}, \(M\le2C\sqrt{h_0}/D_*<\infty\). We next remove the dependence on \(D_*\). Subtract \eqref{dh} at \((x,y)\) and \((x',y-a)\). The free term costs at most \(C D_* h^{-(d+1)/2}\) by \eqref{gtests}.

On the first half of the time integral use the coupling \eqref{flow} for two paths from \(x,x'\). By shrinking \(h_0\) we may assume that its exponential factor is at most two on intervals of length \(h_0\). When subtracting the integrands, a change in the heat gradient costs at most
\(C\|b\|_\infty D_* h^{-(d+2)/2}\), using the Hessian bound. The change in the drift costs \(C\ell(r)D_*h^{-(d+1)/2}\) using the gradient bound. After integration their sum is at most
\[
 C D_* h^{-(d+1)/2}\left(\|b\|_\infty\sqrt h+\int_s^{s+h/2}\ell(r)\dd r\right).
\]
Thus this part is controlled uniformly even for \(s=0\).

On the later half translate the second law by \(a\) to put the two heat gradients at the same argument. The resulting difference of flux densities at \(z\) is
\begin{align*}
 & b_r(z)\,[p_{s,r}(x,z)-p_{s,r}(x',z-a)]\\
 &\hspace{12mm}+[b_r(z)-b_r(z-a)]p_{s,r}(x',z-a).
\end{align*}
The first line has supremum bounded by \(C M D_* h^{-(d+1)/2}\). For the second use \(\ell(r)|a|\) and \eqref{upper}. Since \(r-s\ge h/2\) and \(h\le1\), \(\sqrt{r-s}\,\ell(r)\le C_T\) by \eqref{lbound}. The supremum of the second line is therefore at most \(C_T D_* h^{-(d+1)/2}\). Convolution with the gradient costs \(C(v-r)^{-1/2}\) in \(L^1\). Its integral on the later half is \(O(\sqrt h)\). These estimates show that the Gaussian-tested increment divided by \(D_*h^{-(d+1)/2}\) is bounded by \(C_T+C_T\sqrt{h_0}M\), uniformly in \(e>0\). The approximate identity limit gives the same bound in essential supremum for the untested densities. Taking the supremum over \(h\) gives
\[
             M\le C_T+C_T\sqrt{h_0}M.
\]
A further uniform reduction of \(h_0\) proves \eqref{joint}. This proof also explains why no time integral of \((v-r)^{-1}\) is needed: the late flux is estimated by an \(L^1\) gradient and the early flux has a strictly positive remaining heat time.
\end{proof}

For comparison, the two heat-kernel powers in Lemma~\ref{transition} are also consequences of \cite[Theorem 1.2(i),(ii),(iv)]{MPZ}. The required spatial H\"older modulus of the bounded drift can be checked directly from (A1). For a shift of length \(0<a\le1/4\) the near balls of radius \(2a\) cost \(O(a)\) by the size of \(K\) and the density bound. On \(2a<|z|<1\) the difference costs \(Ca\int_{2a}^1\dd r/r\). The outer part costs \(O(a)\) by unit mass. Convolving the density with \(\varphi_\eta\) preserves the bounds. Thus \(|b_t(x)-b_t(x')|\le C a(1+|\log a|)\le C'a^{1/2}\) uniformly in \(\eta\), with a constant nondegenerate diffusion matrix. The direct proof above gives exactly the tested translation estimate used in the repository.

\begin{lemma}[Near force after one interval of diffusion]\label{gain}
With \(H\) from \eqref{HF}, for \(0<h=v-s\le h_0\) and \(\eta\le R\) one has
\begin{multline}\label{tested}
 \left|\int H(a-y)P_{s,v}(x,\dd y)-\int H(a'-y)P_{s,v}(x',\dd y)\right|\\
 \le C_T R h^{-(d+1)/2}\big(|x-x'|+|a-a'|\big).
\end{multline}
In particular for \(s=t_{k-1}\), \(v\in J_k\), \(k\ge1\), and sufficiently large \(N\),
\begin{equation}\label{oldmean}
 |m_{ij}^s(v)|\le C_T\max_l|\ee_l(s)|
 \qquad\text{for every }j\ne i .
\end{equation}
\end{lemma}
\begin{proof}
In the two integrals of \eqref{tested} use \(z=a-y\) and \(z=a'-y\), respectively. The difference is an integral of \(H(z)\) times the density increment at \(a-z\) and \(a'-z\). Apply \eqref{joint} with translation \(a-a'\) and multiply by \(\|H\|_{L^1}\le CR\) from Lemma~\ref{sizes}. This argument works componentwise, or directly in Euclidean norm by integration of \(|H|\).

Now condition as in Proposition~\ref{restartaccuracy}. In \eqref{tested}, \(x=\widetilde X_j(s)\), \(x'=\overline X_j(s)\) are fixed, as are the two tagged locations \(a=Z_i^s(v)\) and \(a'=\overline X_i(v)\). By \eqref{flow},
\[
 |a-a'|\le e^{\int_s^v\ell}|\ee_i(s)|,\qquad
 |x-x'|=|\ee_j(s)|.
\]
For \(k\ge1\), even on a shortened last block the whole preceding block had length \(\delta\). Hence \(\delta\le h\le2\delta\le h_0\) and
\[
 R h^{-(d+1)/2}=(\delta/h)^{(d+1)/2}\le1 .
\]
The two conditional integrals in \eqref{tested} are precisely the two terms in \(m_{ij}^s(v)\). This proves \eqref{oldmean}.
\end{proof}
This step estimates the expectation of the \emph{difference} of two near forces. Taking the conditional expectation of the absolute difference first would eliminate the translation of the density used in \eqref{tested}. The remaining random difference after centering is exactly the one estimated in \eqref{centrestart}.

\subsection{Estimate of the sampling term}
We now fix a path in \(\mathcal A_N\) for which the integral equations hold and all comparison paths are continuous. These properties hold outside a null set. All sufficiently large \(N\) below may depend on the exponents and the fixed data. Let \(B\in[0,T]\) be any endpoint through which \(\max_i|\ee_i(v)|\le\eta\) for every \(v\le B\). This is a pathwise restriction. All estimates on such prefixes will be uniform in \(B\).

For every nonempty block of \([0,B]\), from \eqref{I2}, \eqref{refprim} and \eqref{refF},
\begin{equation}\label{sampledone}
 \left|\int_{t_k}^t I_{2,i}(v)\dd v\right|\le\sqrt d\,N^{-q}
 \qquad(t_k\le t\le \min(t_{k+1},B)).
\end{equation}
Thus the sampling term can be inserted as a signed error in any block equation. It is the same force-sampling error even when \(I_{1,i}\) is subsequently decomposed through a restart. In particular replacing \(|\int I_{2,i}|\) by \(\int |I_{2,i}|\) would require a different estimate.

For the comparison after the older restart, \eqref{centrestart} gives the second signed error. Restoring its conditional mean using \eqref{oldmean} and \(\sum_jw_{ij}=1\) yields
\begin{align}
 &\left|\int_{t_k}^t [Q_i^v H(Z^s(v))-Q_i^v H(\overline X(v))]\dd v\right| \notag\\
 &\hspace{10mm}\le \sqrt d\,N^{-q}
      +C_T(t-t_k)\max_j|\ee_j(s)|,\qquad s=t_{k-1},\quad k\ge1. \label{sampleold}
\end{align}
The interaction partners defining both batch averages in this formula are the actual partners at \(v\), also when their partition was drawn before \(s\). Knowing those partners was part of the conditioning and introduced no bias in the independent future noises. On the first block set \(s=0\). Then \(Z^0=\overline X\) because both trajectories start from \(\xi_i\) and solve the same reference equation. The left-hand side is zero on that block.

\subsection{Estimate of the change in the evaluation points}
Set \(b_k=\min(t_{k+1},B)\) for any \(k\) with \(t_k<B\). Define the two displacement sizes
\begin{align}
 D_k&=\max_i\sup_{0\le v\le t_k}|\widetilde X_i(v)-\overline X_i(v)|,\notag\\
 U_k&=\max_i\sup_{t_k\le v\le b_k}|\widetilde X_i(v)-Z_i^{t_k}(v)|.
 \label{DU}
\end{align}
For the last prefix block, denote the accumulated size through \(b_k=B\) by \(D_{k+1}\) even if \(B<t_{k+1}\). Put \(U_{-1}=0\). The synchronous bound \eqref{flow} with \(\ell_k=\int_{t_k}^{b_k}\ell(v)\dd v\) gives
\begin{equation}\label{Dstep}
 D_{k+1}\le e^{\ell_k}D_k+U_k.
\end{equation}
Indeed on the current interval \(\widetilde X-\overline X=(\widetilde X-Z^{t_k})+(Z^{t_k}-\overline X)\). The previous running maximum is at most \(D_k\), which is already covered by the right side. The estimate \eqref{lbound} implies that \(\ell_k\le1\) for all large \(N\).

The two current continuations \(Z^{t_k}\) and \(Z^s\), with \(s=t_{k-1}\), start the current interval at points whose difference is bounded by \(U_{k-1}\). Indeed \(Z^{t_k}(t_k)=\widetilde X(t_k)\), whereas \(Z^s(t_k)\) is the older reference continuation at the endpoint of the preceding full block. Using \eqref{flow} again gives
\begin{equation}\label{twofresh}
 \max_i\sup_{t_k\le v\le b_k}|\widetilde X_i(v)-Z_i^s(v)|
    \le U_k+e^{\ell_k}U_{k-1}.
\end{equation}
For \(k=0\), \(s=t_k=0\) and this still holds. In contrast, the difference between \(Z^{t_k}\) and the original reference at time \(v\) is bounded by \(e^{\ell_k}D_k\). Thus there are two different estimates for reference continuations, with different initial separations.

\begin{lemma}[Five integrated drift differences]\label{five}
There are constants \(C_T,A_T\) common to all sufficiently large systems such that, if \(\mathcal A_N\) holds and the error has stayed at most \(\eta\) through \(B\), then on every block up to \(B\),
\begin{align}
 U_k\le{}& \sqrt d\,N^{-q}
       +2 f_N D_{k+1}
       +2 a_N(U_k+e^{\ell_k}U_{k-1}) \notag\\
       &{}+A_T\delta D_k+\sqrt d\,N^{-q}
                       +\ell_k e^{\ell_k}D_k ,\label{Ustep}\\
 a_N={}&C_T\delta(1+|\log\eta|),\qquad
 f_N=C_T\delta(1+|\log R|). \notag
\end{align}
\end{lemma}
\begin{proof}
Fix \(i,k,t\) with \(t_k\le t\le b_k\). The displacement \(\widetilde X_i-Z_i^{t_k}\) is zero at \(t_k\). The two processes use the same noise increments thereafter, so its value at \(t\) is the integral of a drift difference. To display the individual integrands, write \(Q=Q_i^v\) and evaluate all configurations and the drift at \(v\). Inserting the reference configuration and the older restart gives the identity
\begin{align}
 Q K^\eta(\widetilde X)-b(Z_i^{t_k})
 ={}& \big[Q K^\eta(\overline X)-b(\overline X_i)\big] \label{fiveid}\\
 &+\big[QF(\widetilde X)-QF(\overline X)\big] \notag\\
 &+\big[QH(\widetilde X)-QH(Z^s)\big] \notag\\
 &+\big[QH(Z^s)-QH(\overline X)\big] \notag\\
 &+\big[b(\overline X_i)-b(Z_i^{t_k})\big].\notag
\end{align}
Adding the third and fourth brackets gives the near part of \eqref{I1}, and the second bracket supplies its far part. The last bracket changes the evaluation point of the mean field. We estimate the integrals of these five brackets in order.

\emph{The reference force sample.}
The first bracket is \(I_{2,i}\). Its integral is bounded by \eqref{sampledone}, giving the first \(\sqrt d\,N^{-q}\) in \eqref{Ustep}.

\emph{The far-force difference.}
Let \(z=\overline X_i(v)-\overline X_j(v)\). The displacement of the argument of \(F\) is \(\ee_i(v)-\ee_j(v)\), whose norm is at most \(2D_{k+1}\) and also at most \(2\eta\) through \(B\). The segment between the two arguments stays in the \(2\eta\) neighborhood of \(z\). Estimate \eqref{env} therefore bounds the absolute difference of the two forces by \(2C G_R(z)D_{k+1}\). Summing with \(w_{ij}\), integrating to \(t\), and using \eqref{positiverow} with \(a=R\) gives
\[
 \left|\int_{t_k}^t [QF(\widetilde X)-QF(\overline X)]\dd v\right|
       \le 2 f_N D_{k+1}.
\]
It is legitimate to take the absolute value inside the time integral in this step because the row estimate concerns a positive envelope.

\emph{The newly generated near-force difference.}
The third bracket compares \(\widetilde X\) with \(Z^s\). For either argument the separation is within \(c_0\eta\) of the original reference separation \(z\): this is immediate for \(\widetilde X\), and for \(Z^s\) it follows from \eqref{flow} and the error bound at \(s\). Taking \(c_0=2+2\exp(\int_0^T\ell)\) suffices for all labels and intermediate points of the segment. Since \(\eta/R\to0\), the hypothesis of \eqref{env} holds with this \(c_0\). The two endpoint displacements now cost at most \(2(U_k+e^{\ell_k}U_{k-1})\) by \eqref{twofresh}. Applying \eqref{positiverow} with \(a=\eta\) gives
\[
 \left|\int_{t_k}^t [QH(\widetilde X)-QH(Z^s)]\dd v\right|
       \le 2 a_N(U_k+e^{\ell_k}U_{k-1}).
\]
Here the coefficient carrying \(|\log\eta|\) multiplies the current and preceding \emph{fresh} displacements. Inserting a bound by the whole \(D_{k+1}\) at this point would lose that information.

\emph{The inherited near-force difference.}
Apply \eqref{sampleold} to the fourth bracket. Since \(s\le t_k\) and \(t-t_k\le\delta\), its integral has norm at most
\(A_T\delta D_k+\sqrt d\,N^{-q}\). More explicitly, its two parts are the integral of a conditional mean bounded by \(C_TD_k\) at each time, and the centered integral estimated by Proposition~\ref{restartaccuracy}. Replacing the first by an absolute-slope estimate would give an extra factor of order \(|\log\eta|\) on \(D_k\). Indeed, on the annulus \(\eta<|z|<R\) even the truncated near force has absolute-slope estimate with radial integral \(\log(R/\eta)=\beta\log N-(d+1)\log L_N\). Over one interval it would enter with coefficient of order \(\delta\log(R/\eta)\). Over \(T/\delta\) intervals its accumulated coefficient would be of order \(T\log(R/\eta)\). Using the signed conditional mean in \eqref{tested} reduces the per-interval coefficient of the inherited displacement to \(C_T\delta\).

\emph{The change of mean-field drift.}
Apply the Lipschitz bound \eqref{lbound} to the last bracket and compare the two trajectories by \eqref{flow} started at \(t_k\). This yields
\[
 \int_{t_k}^t |b_v(\overline X_i(v))-b_v(Z_i^{t_k}(v))|\dd v
       \le \int_{t_k}^t \ell(v)e^{\int_{t_k}^v\ell}D_k\dd v
       \le \ell_k e^{\ell_k} D_k .
\]
All five bounds are valid at every endpoint of the block. Adding them, then maximizing over \(i\) and \(t\), proves \eqref{Ustep}.
\end{proof}

\subsection{End of the proof}
We give the iteration explicitly. On a single block the near coefficient behaves as
\[
 a_N=C_T L_N^{-2}(1+\beta\log N)=O_T(L_N^{-1}),
\]
whereas the far coefficient has the bound
\[
 f_N=C_T L_N^{-2}\big(1+(d+1)\log L_N\big).
\]
In particular, for all sufficiently large \(N\) one has simultaneously
\begin{equation}\label{absorb}
 2(a_N+f_N)\le\tfrac12,\qquad 4a_Ne\le\tfrac14,\qquad
                  0\le \ell_k\le1 .
\end{equation}
Only the smallness of \(a_N\) on a \emph{single} interval is needed. The sum of \(a_N\) over all intervals is of order \(\log N\), so keeping track of which error it multiplies in \eqref{Ustep} is essential.

\begin{lemma}[One block of the iteration]\label{onestep}
Put \(\epsilon=\sqrt d\,N^{-q}\). Under \eqref{absorb}, \eqref{Dstep} and \eqref{Ustep} imply
\begin{align}
 D_{k+1}+U_k &\le (1+g_k)(D_k+U_{k-1})+8\epsilon,\label{onerec}\\
 g_k&=8f_N e^{\ell_k}+4A_T\delta+5\ell_k e^{\ell_k}.\notag
\end{align}
\end{lemma}
\begin{proof}
Substitute the right side of \eqref{Dstep} into the \(2f_ND_{k+1}\) term. Bringing the current fresh displacement to the left gives
\[
 [1-2(a_N+f_N)]U_k
 \le 2\epsilon + 2a_Ne^{\ell_k}U_{k-1}
         +(2f_Ne^{\ell_k}+A_T\delta+\ell_k e^{\ell_k})D_k .
\]
The two smallness conditions of \eqref{absorb} yield
\[
 U_k\le 4\epsilon+\tfrac14 U_{k-1}
             +(4f_Ne^{\ell_k}+2A_T\delta+2\ell_k e^{\ell_k})D_k .
\]
Use \eqref{Dstep} once more to bound \(D_{k+1}+U_k\) by \(e^{\ell_k}D_k+2U_k\). Since \(e^r\le1+r e^r\) for \(r\ge0\), the resulting coefficient of \(D_k\) is at most \(1+g_k\). The coefficient of \(U_{k-1}\) is at most \(1/2\le1+g_k\). This proves \eqref{onerec}.
\end{proof}

\begin{proof}[Proof of Theorem~\ref{main}]
Fix a prefix \([0,B]\) as in Section~\ref{conv}. For \(B=0\) the accumulated error is zero. Otherwise at most \(m_B=\lceil B/\delta\rceil\le1+T/\delta\) blocks occur, with the final block shortened at \(B\). The definitions of \(D_k,U_{k-1}\) at shared endpoints agree from consecutive blocks. Thus \eqref{onerec} can be iterated from \(D_0=U_{-1}=0\). Using \(1+g_k\le e^{g_k}\) gives
\begin{equation}\label{iterbound}
 \max_i\sup_{v\le B}|\ee_i(v)|
 \le D_{m_B}+U_{m_B-1}
 \le 8m_B\epsilon\exp\left(\sum_{k=0}^{m_B-1}g_k\right).
\end{equation}
Indeed unfolding the recursion gives a sum of at most \(m_B\) copies of the input \(8\epsilon\), each multiplied by the product of factors from the subsequent intervals. Bounding every such product by the exponential in \eqref{iterbound} is valid since all \(g_k\) are nonnegative.

The first term in \(g_k\) contributes at most \(8e m_B f_N\). Here the absolute logarithm is \(|\log R|\), so that
\[
 m_B f_N\le C_T(T+\delta)(1+|\log R|)
       \le C_T(1+\log L_N).
\]
The second term has sum bounded by \(4A_T(T+\delta)\), and the third has sum at most \(5e\int_0^T\ell(v)\dd v\). The latter integral is bounded independently of \(\eta\) by Lemma~\ref{regular}. We have therefore shown, with some finite constants \(C_T,c_T\) and for all prefix endpoints \(B\) under consideration,
\begin{equation}\label{beforeexit}
 \max_i\sup_{v\le B}|\ee_i(v)|
 \le C_T(1+T L_N^2)N^{-q}\exp(c_T\log L_N)
 \le C'_T N^{-q}L_N^{c_T+2}.
\end{equation}
The threshold on \(N\) for the good event may also depend on \(\gamma\). The exponent gap \(q-\max(\alpha,\beta)>0\) in \eqref{qmargin} is independent of \(T\). For any fixed \(T\), taking logarithms shows that \(L_N^{c_T+2}=o(N^{q-\max(\alpha,\beta)})\), since \(\log L_N/\log N\to0\). It follows that the right side of \eqref{beforeexit} is strictly below both \(N^{-\alpha}\) and \(\eta\) for large \(N\).

If some label reached \(\eta\) by time \(T\), there would be a first such time \(B\), because the paths are continuous and there are finitely many labels, all starting from zero displacement. Up to and including that \(B\) all displacements are at most \(\eta\), hence \eqref{beforeexit} applies. It gives a strict bound below \(\eta\) at the hitting time, a contradiction. Thus \eqref{beforeexit} applies through \(T\), and also gives a strict bound below \(N^{-\alpha}\). Up to a null set the event in \eqref{goal} is contained in \(\mathcal A_N^c\). Estimate \eqref{probA} proves the assertion. The estimates hold for all sufficiently large members of the sequence; any finitely many initial indices can be excluded by increasing the particle-count threshold \(N_0\).
\end{proof}

\paragraph{Formal verification.}
The accompanying Lean 4 project \code{RBM\_MeanField} \cite{RBM1} proves the assertion from the integral equations, driver law and mild-density hypotheses. Its declaration \code{critical\_rbm\_extension} treats the entire force class \eqref{force}. The two heat-integral forces of Corollary~\ref{examples} are checked by \code{integratedGreenForces\_critical}. In the proof of the general theorem, \code{critical\_accuracy\_probability} bounds the failure of the joint event in Section~\ref{lln}. The declarations \code{short\_transition\_increment} and \code{restart\_mean\_after\_lag} give the tested transition increment and its application in \eqref{oldmean}. Finally \code{stopped\_step} and \code{stopped\_iteration} implement \eqref{Ustep} and \eqref{iterbound}. The explicit probability event for the elliptic forces can be checked in the repository by running
\begin{center}
\code{lake env lean checks/CriticalRBMTrajectoryBounds.lean}.
\end{center}
The two sides of the comparison in that check use the same mollified kernel as \eqref{rbm} and \eqref{mf}.

\paragraph{Acknowledgment.}
OpenAI Codex assisted with the mathematical exposition and the Lean formalization.

\end{document}